\documentclass{article}
\usepackage{amsmath, amssymb, amsthm}
\newtheorem{theorem}{Theorem}
\newtheorem{lemma}{Lemma}
\usepackage{xcolor}
\usepackage[sorting=none, backend=biber]{biblatex}
\title{Units in the Group Ring $RC_3$ for Imaginary Quadratic $R$}
\author{Efrat (Effie) Shani}
\date{}

\begin{document}

\maketitle
Abstract: 

We describe the units in $RC_3$ where $R$ is the ring of integers of quadratic imaginary number field. Moreover, we compute the units of the norm-reduced group ring and its Swan subgroup. 
\section{Introduction}
Determining the structure of the unit group $U(RG)$ of an integral group ring and computing its Swan subgroup are central problems in the study of group rings. For the cyclic group $C_3$, classical results of Higman \cite{higman1940units} and Herman \cite{herman2006trivial} show that the units of $\mathbb{Z}C_3$ and $\mathbb{Z}[\omega]C_3$ are only trivial. In \cite{shani2024trivial}, we calculated the units of their respective norm-reduced group rings and determined their Swan subgroups. In a previous paper, we proved that the norm-reduced group ring of $RC_3$ has only trivial units when $R$ is the ring of integers of a totally real number field. This allowed us to compute its Swan subgroup and describe the units in the group ring itself. 
When $R$ is the ring of integers of an imaginary quadratic number field (excluding $\mathbb Z[\omega]$), we have non-trivial units of infinite order in both the norm-reduced group ring and the full group ring. While the group isomorphism type of $U(RC_3)$ is known, an explicit generator for the infinite cyclic part has not previously been described. 
In this paper, we determine the unit group $U(RC_3)$ explicitly, compute the units of its norm-reduced group ring, and use this characterization to calculate its Swan subgroup.
\subsection{Algebraic Setup}
Let $K = \mathbb{Q}(\sqrt{-d})$ with $d$ not square-free, $d > 1$, $d\neq3$, and let
$R = \mathcal{O}_K$
be its ring of integers. 
\\
Let $C_3 = \langle g \mid g^3 = 1 \rangle$, and consider the group ring:
$$
RC_3 = \{ a + bg + cg^2 \mid a,b,c \in R \}.
$$
Over the field $K$, we have the isomorphism $\Phi$:
$$
KC_3 \cong K \oplus K(\omega),
$$
where $\omega$ is a primitive cube root of unity, $\omega=\frac{-1+\sqrt{-3}}{2}$ satisfying
$$
\omega^2 + \omega + 1 = 0.
$$
The isomorphism is given by:
$$
a + bg + cg^2 \mapsto (a+b+c,\; a + b\omega + c\omega^2).
$$

A maximal order, $\mathcal{M}$, in $KC_3$ is:
$$
\mathcal{M}\cong R \oplus \mathcal{O}_{K(\omega)},
$$
where $\mathcal{O}_{K(\omega)}$ is the ring of integers of $K(\omega)=\mathbb Q(\sqrt{-d},\sqrt{-3})$. For convenience, let $L=K(\omega)$. 

We have:
$$
RC_3 \subseteq \mathcal{M}.
$$

$L$ is a CM field of degree $4$, whose maximal real subfield is $F$.
\\
If $(d,3)=1$ then, 
$$
F = \mathbb{Q}(\sqrt{3d}).
$$
If $(d,3)\neq1$, we can write $d=3f$, with $(f,3)=1$ because $d$ is square free. In those cases, the maximal real subfield is,  $$F=\mathbb{Q}(\sqrt{f}).$$ 

We first describe the image of $RC_3$ inside $R \oplus \mathcal{O}_{L}$.

Let
$$
x = a + bg + cg^2 \in RC_3.
$$

Then
$$
u_1 = a+b+c \in R, \quad
u_2 = a + b\omega + c\omega^2 \in \mathcal{O}_{L}.
$$

Using $\omega^2 = -1 - \omega$, we rewrite:
$$
u_2 = (a-c) + (b-c)\omega.
$$
Let,
$$
A = a - c, \quad B = b - c.
$$

We pull back the element $(u_1,u_2)=(u_1, A+B\omega)$ to $\mathcal{M}$. If we wish that element to be in $RC_3$, we  must force $a,b,c\in R$. That is, 
\begin{equation*}
    \begin{cases} 
    a+b+c=u_1  \\
    a-c= A\\
    b-c= B.
    \end{cases}
    \end{equation*}
Can be simplified to $3c=u_1-(A+B)$.

Since $c\in R$, $A+B-u_1\equiv0 \mod 3R$.

Therefore, the image of $RC_3$ is not the full direct product. Instead, it consists of pairs
$$
(u_1, A+B\omega) \quad \text{with} \quad  u_1, A, B\in R
$$
satisfying the congruence condition:
$$
u_1 \equiv A+B \mod 3R.
$$

\subsection{Units}

\begin{theorem}[Dirichlet's Unit Theorem]
    The group of units is a finitely generated and its rank $r=r_1+r_2-1$ where $r_1$ is the number of real embeddings and $r_2$ is the number of pair complex embeddings.
\end{theorem}

We know,  $U(R) = \{ \pm 1 \}$.
%, when $d\neq1$ and $U(R) = \{ \pm 1 \, \pm i\}$ when $d=1$ $i=\sqrt{-1}$.

We define the trivial units in $RC_3$ as $TU(RC_3):= \{ ug | u\in U(R), g\in C_3\}$.

Using Dirichlet's Unit Theorem, we know the rank of $U(\mathcal{M})$ will be $1$, and $U(RC_3)$ shares the same rank as the maximal order as it has finite index in $\mathcal{M}$. Moreover, $U(RC_3)$ will have $6$ trivial units by definition. Overall, $U(RC_3)\cong C_6 \times \mathbb Z$. In this paper, we describe specifically what is the generator of the infinite part. 
\begin{theorem} [Hasse-Index Theorem]
    $[U(\mathcal{O}_L) : \mu\langle\epsilon\rangle]=m=1,2$. Where $\mu$ is the group of the roots of unity in $L$ and $\epsilon$ is the fundamental unit of $F$.
\end{theorem} 
    \cite[page ~195]{frohlich1991algebraic}.
\begin{theorem} 
The units of the biquadratic field $L$ are either:
\begin{equation*}
\begin{cases}
 U(\mathcal{O}_L)\cong \langle -\omega \rangle \times \langle\epsilon\rangle \\
 U(\mathcal{O}_L)\cong \langle -\omega \rangle \times \langle u \rangle \end{cases}
\end{equation*}
where $u^2=\zeta\epsilon$, $\zeta\in\langle-\omega\rangle$.
\end{theorem}
\begin{proof}
    Apply Hasse-Index Theorem  to $L=\mathbb Q(\sqrt{-d}, \omega)$.  
\end{proof}

From the isomorphism $\Phi$, the unit group of the maximal order satisfies:
$$
U(\mathcal{M}) \cong U(R) \times U(\mathcal{O}_{L}).
$$

This helps us to find the units in $RC_3$ as,
$$
U(RC_3) = U(\mathcal{M}) \cap RC_3.
$$
That is, an element $x=a+bg+cg^2$ is a unit if and only if it is mapped to a unit $(\pm1, A+B\omega)$ such that $A+B\equiv \pm 1 \mod 3R$.

\subsection{Note on reduction modulo $3R$}
Recall that the ring of integers $R$ depends on $d \mod 4$:
\begin{itemize}
\item If $d \equiv 1,2 \mod{4}$:
$R=\mathbb{Z}[\sqrt{-d}]$
\item If $d \equiv 3 \mod{4}$:
$R=\mathbb{Z}\left[\frac{1+\sqrt{-d}}{2}\right]$
\end{itemize}
If $d \equiv 3 \mod{4}$, our ring $R$ contains the element $\frac{1+\sqrt{-d}}{2}$. When $A+B$ is computed, we get an expression with denominator $2$, and we still need to know its residue modulo $3R$. Since $(2,3)=1$, we can look at the localized ring $R_{(3)} = S^{-1}R$ (where $S = \mathbb{Z} \setminus 3\mathbb{Z}$), which contains $\frac{1}{2}$ (specifically, $\frac{1}{2} \equiv -1 \mod{3R_{(3)}}$). Since there is an isomorphism $R/3R \cong R_{(3)}/3R_{(3)}$, checking whether $A+B \equiv \pm 1 \mod{3R}$ is equivalent to checking whether $A+B \equiv \pm 1 \mod{3R_{(3)}}$ \cite[p.~227]{zariski1958commutative}. Throughout the paper, we will use $\mod 3R$ to refer to either rings. 

\section{Finding Explicit Units in $RC_3$}
A unit $x \in RC_3$ corresponds to a pair
$$(\pm 1, A+B\omega) \in U(R) \times U(\mathcal{O}_{L})$$
such that
$$A+B \equiv \pm 1 \mod3R.$$
We are now ready to describe the specific unit generator. 
\subsection{Case I: $(d,3)=1$ with Hasse index $m=1$} 
Since $m=1$, $$U(\mathcal{O}_L)\cong \langle-\omega\rangle \times \langle \epsilon \rangle.$$
If $(d,3)=1$, the fundamental unit lives in $\mathcal{O}_F$ where $F=\mathbb Q(\sqrt{3d}).$ $$\epsilon= \alpha +\beta\sqrt{3d} \quad \text{with} \quad \alpha,\beta \in \frac{1}{2}\mathbb Z$$ Using its conjugate (which is also a fundamental unit), rewriting $\bar{\epsilon}$ in the $\omega$-basis gives $$\alpha -\beta\sqrt{3d}=\alpha +\beta(\sqrt{-3}\sqrt{-d})=\alpha+\beta(2\omega+1)(\sqrt{-d})=(\alpha+\beta\sqrt{-d})+(2\beta\sqrt{-d})\omega.$$
Then $A+B\omega=(\alpha+\beta\sqrt{-d})+(2\beta\sqrt{-d})\omega$. That means, we need $A+B=\alpha+3\beta\sqrt{-d}\equiv\alpha\equiv\pm 1 \mod 3R$.

\begin{lemma}
    If $(d,3)=1$, $\alpha\not\equiv0 \mod 3R$ (so it is always $\pm1$)
\end{lemma} 
 \begin{proof} The norm of $\epsilon$ is $\pm1$ because $\epsilon$ is a unit.   $N(\epsilon)=\alpha^2-3d\beta^2\equiv \alpha^2 \mod 3R$. This means, $\pm1 \equiv \alpha^2 \mod 3R$
\end{proof}

We can now describe exactly the units in $RC_3$, in that case. $$U(RC_3)= TU(RC_3) \times \langle v\rangle$$ where $v=a+bg+cg^2$ with 
\begin{equation*}
    \begin{cases} 
    a+b+c=\pm 1  \\
    a-c= \alpha+\beta\sqrt{-d}\\
    b-c= 2\beta\sqrt{-d}
    \end{cases}
    \end{equation*}
To know if $a+b+c=1$ or $a+b+c=-1$, we check the congruence of $A+B \mod 3R$.

Solving the system of equations leads to: $$a=\frac{2\alpha+1}{3}, b=\frac{1-\alpha+3\beta\sqrt{-d}}{3}, c=\frac{-3\beta\sqrt{-d}+1-\alpha}{3}.$$
Similarly, if $A+B\equiv-1 \mod 3R$, we get: $$a=\frac{2\alpha-1}{3}, b=\frac{-1-\alpha+3\beta\sqrt{-d}}{3}, c=\frac{-3\beta\sqrt{-d}-1-\alpha}{3}.$$

\subsection{Case II. $(d,3)=1$ with Hasse index $m=2$}
When $m=2$, the unit group of the maximal order is
$$
U(\mathcal{M}) \cong U(R) \times U(\mathcal{O}_L) = \{\pm 1\} \times \langle -\omega \rangle \times \langle u_L \rangle,
$$
where $u_L \in U(\mathcal{O}_L)$ satisfies $u_L^2 = \zeta\epsilon$ for some root of unity $\zeta \in \langle -\omega \rangle$ and $\epsilon = \alpha + \beta\sqrt{3d}$ is the fundamental unit of $F = \mathbb{Q}(\sqrt{3d})$.

Since $\epsilon = \zeta^{-1}u_L^2 \in U(\mathcal{O}_L)$ (and its conjugate $\bar{\epsilon}$) has the exact same $\omega$-basis expansion as in Case I, Lemma 1 still applies and gives a unit $v \in U(RC_3)$ projecting to $\epsilon$. Thus $H := TU(RC_3) \times \langle v \rangle$ is a subgroup of $U(RC_3)$ that would map to $\langle -\omega \rangle \times \langle \epsilon \rangle$ under $\Phi$. Because $TU(RC_3) \cong C_6$ already accounts for all torsion units in $U(RC_3)$ and $\langle -\omega \rangle \times \langle \epsilon \rangle$ has prime index $m = 2$ inside $U(\mathcal{O}_L) = \langle -\omega \rangle \times \langle u_L \rangle$, there are only two possibilities:
\begin{enumerate}
    \item $U(RC_3) = H$ (the same unit group as in Case I), or
    \item the projection of $U(RC_3)$ onto $U(\mathcal{O}_L)$ is all of $\langle -\omega \rangle \times \langle u_L \rangle$.
\end{enumerate}
We rule out the second possibility by choosing a unit $z\in U(\mathcal{O}_L)$ such that $z \notin \langle -\omega \rangle \times \langle \epsilon \rangle$, with $z^2=\pm \epsilon$. (This exists by multiplying $u_L$ by a suitable $\zeta$, since every $\zeta\in\langle-\omega\rangle$ is a square up to sign.) 
Let,
$$
z = A_L + B_L\omega \in U(\mathcal{O}_L), \quad  A_L, B_L \in R.
$$
We will show that this unit cannot come from $U(RC_3)$ by showing $A_L+B_L \not\equiv \pm1 \mod 3R$.
Let $\sigma \in \operatorname{Gal}(L/\mathbb{Q})$ denote complex conjugation, which fixes $F = \mathbb{Q}(\sqrt{3d})$ while sending $\sqrt{-d} \mapsto -\sqrt{-d}$ and $\omega \mapsto \omega^2 = -1 - \omega$. Applying $\sigma$ to $z^2 = \pm\epsilon$ gives $\sigma(z)^2 = \pm\epsilon = z^2$, so $\sigma(z) = \pm z$. Since $\sigma$ can't fix $z$ (or else $\epsilon$ is not the fundamental unit in $F$), we must have $\sigma(z) = -z$. Comparing coefficients in
$$
\sigma(A_L+B_L\omega)=\sigma(A_L)+\sigma(B_L\omega)=(\overline{A_L} - \overline{B_L}) - \overline{B_L}\omega = \sigma(z) = -z = -A_L - B_L\omega
$$
yields $\overline{B_L} = B_L$ and $A_L + \overline{A_L} = B_L$. In particular, since $B_L$ is fixed under $\sigma$, $B_L$ has no $\sqrt{-d}$-component. Writing $A_L = x_1 + y_1\sqrt{-d}$ ($x_1, y_1 \in \frac{1}{2}\mathbb{Z}$) gives $2x_1 = B_L$, so
$$
A_L + B_L = \frac{3}{2}B_L + y_1\sqrt{-d} \equiv y_1\sqrt{-d} \mod{3R}.
$$
Whether $y_1 \equiv 0 \mod{3R}$ (giving $A_L + B_L \equiv 0 \mod{3R}$) or $y_1 \not\equiv 0 \mod{3R_{(3)}}$ (leaving a nonzero $\sqrt{-d}$-component modulo $3R$), we have $A_L + B_L \not\equiv \pm 1 \mod{3R_{(3)}}$. Hence $z$ does not lift to $U(RC_3)$, forcing $U(RC_3) = H = TU(RC_3) \times \langle v \rangle$, with $v = a + bg + cg^2$ given by the exact same system and formulas as in Case I.

\subsection{Case III. $(d,3)=3$}

\begin{lemma}
Let $d > 3$ be a square-free integer with $(d, 3) = 3$, so $d = 3f$ with $(f, 3) = 1$, and let $L = \mathbb{Q}(\sqrt{-d}, \omega) = \mathbb{Q}(\sqrt{f}, \omega)$ with maximal real subfield $F = \mathbb{Q}(\sqrt{f})$. Then the Hasse unit index $m = [U(\mathcal{O}_L) : \langle -\omega \rangle \times \langle \epsilon \rangle]$ is always $m = 1$ (i.e., $m$ cannot be $2$).
\end{lemma}
\begin{proof}
Suppose to the contrary that $m = 2$, so there exist a fundamental unit $u_L \in U(\mathcal{O}_L)$ and a root of unity $\zeta \in \langle -\omega \rangle$ such that
$$
u_L^2 = \zeta\epsilon,
$$
where $\epsilon$ is the fundamental unit of $F = \mathbb{Q}(\sqrt{f})$. Since every element of $\langle -\omega \rangle = \{\pm 1, \pm\omega, \pm\omega^2\}$ has the form $\pm(\omega^j)^2$ for some $j \in \{0, 1, 2\}$ (as $\omega = (\omega^2)^2$), we may write $\zeta = \pm(\omega^j)^2$ and replace $u_L$ by $\omega^{-j}u_L \in U(\mathcal{O}_L)$ to assume without loss of generality that
$$
u_L^2 = \pm\epsilon \in F.
$$
Since $u_L \in L = F(\sqrt{-3})$ and $[L : F] = 2$, $u_L \in \sqrt{-3}\,F$ (it can't be in $F$, or else $\epsilon$ is not the fundamental unit). 
If $u_L = \gamma\sqrt{-3}$ for some $\gamma \in F$, then $u_L^2 = -3\gamma^2 = \pm\epsilon$. Setting $\delta = 3\gamma \in F$, we have $\delta^2 = \mp 3\epsilon \in \mathcal{O}_F$, so $\delta \in \mathcal{O}_F$ because $\mathcal{O}_F$ is integrally closed. Passing to principal ideals in $\mathcal{O}_F$ gives
    $$
    (3) = (3\epsilon) = (\delta)^2,
    $$
    since $\epsilon$ is a unit. However, because $(f, 3) = 1$, the prime $3$ is unramified in $F$, meaning $(3)$ either factors into distinct prime ideals or it is prime. Either way, it cannot be a square. Thus $m = 2$ is impossible.
\end{proof}

Let $d=3f$. Recall, 
$$F=\mathbb Q(\sqrt{f}).$$ So $\epsilon=\alpha+\beta\sqrt{f}=(\alpha-\frac{\beta\sqrt{-d}}{3})+(\frac{-2\beta\sqrt{-d}}{3})\omega$.
$$A=\alpha-\frac{\beta\sqrt{-d}}{3}, B=\frac{-2\beta\sqrt{-d}}{3}$$
$$A+B=\alpha-\beta\sqrt{-d}$$
$A+B\equiv \pm 1 \mod 3R$ can only make sense if $\beta=0 \mod 3R$ because $\sqrt{-3f}$ is never congruent to $0\mod 3R$.

\begin{lemma}
Let $F = \mathbb{Q}(\sqrt{f})$ be a real quadratic field with $\gcd(f,3)=1$, and let $\varepsilon = \alpha + \beta\sqrt{f}$ be its fundamental unit. If $\beta \equiv 0 \mod 3 R$, then $\alpha \equiv \pm 1 \mod 3 R$.
\end{lemma}

\begin{proof}
Since $\epsilon$ is a unit in $\mathcal{O}_F$ we have:
\begin{equation*}
\alpha^2 - f\beta^2 = \pm 1
\end{equation*}
%Evaluating equation (1) as a congruence relation strictly modulo the rational integer ring $3\mathbb{Z}$ yields:
$$ \alpha^2 - f\beta^2 \equiv \pm 1 \mod 3 R$$
Since $\beta \equiv 0 \mod 3 R$. Substituting this value into the congruence eliminates the radical coefficient term:
$$ \alpha^2 - f(0)^2 \equiv \alpha^2 \equiv \pm 1 \mod 3 R$$
Because a perfect square cannot be congruent to $-1 \mod 3 R$, the norm orientation is forced to be $1$, reducing the constraint to:
$$ \alpha^2 \equiv 1 \mod 3 R$$
Thus, the congruence holds if and only if $\alpha \equiv \pm 1 \mod 3 R$. 

\end{proof}

If that is the case we solve the same system of equation as above and generate our units. Else, we need to examine different units.
\\ Assume $\beta\equiv \pm 1 \mod 3 R$. Then,
$\epsilon^2=(\alpha+\beta\sqrt{f})^2=\alpha^2+\beta^2 f+2\alpha\beta\sqrt{f}$.  Convert to $\omega$-base using $$\sqrt{f}\leftrightarrow \frac{-\sqrt{-d}}{3}+\frac{-2\sqrt{-d}}{3}\omega.$$ So now, $A+B=\alpha^2+\beta^2f-2\alpha\beta\sqrt{-d}\equiv\alpha^2+f+\alpha\beta\sqrt{-d} \mod 3.$ We need the term $\alpha\beta\sqrt{-d}\equiv 0 \mod 3 R$, since we assume $\beta=\pm 1 \mod 3 R$ we depend completely on $\alpha \mod 3 R$.
\begin{itemize}
    \item If $\alpha\equiv 0 \mod 3 R$, $A+B=f\equiv \pm 1 \mod 3 R$ and we use this unit, $\epsilon^2$ to find our explicit description of units in $RC_3$. \\
As before, if it is $1$ we solve the linear system of equations
\begin{equation*}
    \begin{cases} 
    a+b+c=\pm 1  \\
    a-c= A=\alpha^2+\beta^2-\frac{2\alpha\beta\sqrt{-d}}{3}\\
    b-c= B= \frac{-4\alpha\beta\sqrt{-d}}{3}
    \end{cases}
    \end{equation*}

    \item If both $\beta\equiv \pm1 \mod 3 R$ and $\alpha\equiv \pm1 \mod 3 R$. An important observation is that in that case $f\equiv -1 \mod 3 R$. 
\begin{lemma}
    Let $\epsilon=\alpha+\beta\sqrt{f}$. If $\beta\equiv \pm1 \mod 3 R$ and $\alpha\equiv\pm1 \mod 3 R$, then $f\equiv-1 \mod 3 R$. 
\end{lemma}
\begin{proof}
Let $\varepsilon = \alpha + \beta\sqrt{f}$ be a unit in $\mathcal{O}_F$, so its norm satisfies $N(\varepsilon) = \alpha^2 - f\beta^2 = \pm 1$. 

Reducing this equation modulo $3$, since $\alpha \equiv \pm 1 \mod 3 R$ and $\beta \equiv \pm 1 \mod 3 R$, their squares satisfy $\alpha^2 \equiv 1 \mod 3 R$ and $\beta^2 \equiv 1 \mod 3 R$. Substituting these into the norm equation yields:
$$ 1 - f \equiv \pm 1 \mod 3 R$$

We analyze the two cases for the sign of the norm:
\begin{itemize}
    \item If $N(\varepsilon) = 1$, then $1 - f \equiv 1 \mod 3 R\implies f \equiv 0 \mod 3 R$, which contradicts the assumption that $(3, f) = 1$.
    \item If $N(\varepsilon) = -1$, then $1 - f \equiv -1 \mod 3 R\implies -f \equiv -2 \mod 3 R\implies f \equiv 2 \equiv -1 \mod 3 R$.
\end{itemize}
Thus, it must hold that $f \equiv -1 \mod 3 R$.
\end{proof} 
We first check $$\epsilon^3=\alpha^3+3\alpha\beta^2f+(3\alpha^2\beta+\beta^3f)\sqrt{f}.$$ Convert to $\omega$-base and compute, $$A+B=\alpha^3+3\alpha\beta^2f-3\alpha^2\beta\sqrt{-d}-\beta^3f\sqrt{-d}.$$ $$A+B\equiv\alpha-\beta\sqrt{-d} \mod 3.$$ So this unit is congruent to the same $A+B$ as $\epsilon$, which we can't compute $\mod 3 R$ because $\beta \neq 0 \mod 3 R$. 
Finally, $$\epsilon^4=(\alpha^2+\beta^2 f+2\alpha\beta\sqrt{f})^2=\alpha^4+6f\alpha^2\beta^2+\beta^4f^2+(4\alpha^3\beta+4f\alpha\beta^3)\sqrt{f}.$$ 
After converting to $\omega$-basis, we get $$A=\alpha^4+6f\alpha^2\beta^2+\beta^4f^2-\frac{4\alpha^3\beta\sqrt{-d}}{3}-\frac{4f\alpha\beta^3\sqrt{-d}}{3},$$
$$B=\frac{-8\alpha^3\beta\sqrt{-d}}{3}-\frac{8f\alpha\beta^3\sqrt{-d}}{3}.$$
We check $$A+B=\alpha^4+6f\alpha^2\beta^2+\beta^4f^2-4\alpha\beta(\alpha^2+f\beta^2)\sqrt{-d}.$$ $$\alpha^4+6f\alpha^2\beta^2+\beta^4f^2-4\alpha\beta(\alpha^2+f\beta^2)\equiv 1+0+1 \mp(1-1) \equiv -1  \mod 3.$$ That tells us when $\epsilon^4$ is needed we must solve the system of equations 
\begin{equation*}
    \begin{cases} 
    a+b+c=-1   \\
    a-c= A=\alpha^4+6f\alpha^2\beta^2+\beta^4f^2-\frac{4\alpha^3\beta\sqrt{-d}}{3}-\frac{4f\alpha\beta^3\sqrt{-d}}{3}\\
    b-c= B= \frac{-8\alpha^3\beta\sqrt{-d}}{3}-\frac{8f\alpha\beta^3\sqrt{-d}}{3}
    \end{cases}
    \end{equation*}
\end{itemize}
As we cover all possible $\alpha, \beta \mod 3 R$, we covered all such fields.

\section{Norm-Reduced Group Ring and Swan Subgroups}
Let $RC_{3_{nr}} = RC_3 / \langle \Sigma \rangle$, where $\Sigma = 1 + g + g^2$, and let $\mathcal{M}_{nr} \cong \mathcal{O}_L$ denote the corresponding component of the maximal order $\mathcal{M} \cong R \oplus \mathcal{O}_L$ under the second projection of $\Phi : KC_3 \xrightarrow{\sim} K \oplus L$ ($g \mapsto (1, \omega)$). We first show that the unit group $U(RC_3)$ embeds into $U(RC_{3_{nr}})$.

\begin{lemma}
The natural quotient map $\pi : RC_3 \twoheadrightarrow RC_{3_{nr}}$ induces an injective group homomorphism
$$
\pi^\times : U(RC_3) \hookrightarrow U(RC_{3_{nr}}).
$$
\end{lemma}

\begin{proof}
Suppose $x \in \ker(\pi^\times)$, so $x = 1 + n\Sigma = (1 + n) + ng + ng^2$ for some $n \in R$. Since $d > 3$, we have $U(R) = \{\pm 1\}$, so the augmentation map $\varepsilon : RC_3 \to R$ gives $\varepsilon(x) = 1 + 3n \in \{\pm 1\}$. Because $3 \nmid 2$ in $R$, this forces $n = 0$ and $x = 1$. Hence $\pi^\times$ is injective.
\end{proof}

Identifying $U(RC_3)$ with its image $\pi^\times(U(RC_3))$, we obtain a chain of subgroups
$$
U(RC_3) \le U(RC_{3_{nr}}) \le U(\mathcal{M}_{nr}),
$$
where $U(\mathcal{M}_{nr}) \cong U(\mathcal{O}_L)$ via the isomorphism $\bar{\varphi} : RC_{3_{nr}} \xrightarrow{\sim} R[\omega] \subseteq \mathcal{O}_L$ ($\bar{g} \mapsto \omega$) induced by $\Phi$. We determine $U(RC_{3_{nr}})$ across the four cases from Section~2:

\begin{itemize}
    \item \textbf{Case I: $(d,3)=1$, $m=1$.} Both $U(RC_3)$ and $U(\mathcal{M}_{nr}) \cong U(\mathcal{O}_L)$ are isomorphic to $\langle -\omega \rangle \times \langle \epsilon \rangle$. Thus $U(RC_{3_{nr}})$ is squeezed between two equal groups, giving $U(RC_{3_{nr}}) \cong U(RC_3)$.
\item \textbf{Case II: $(d,3)=1$, $m=2$.} Under the induced isomorphism $\bar{\Phi}: KC_3/\langle\Sigma\rangle \xrightarrow{\sim} L$, we have $U(\mathcal{M}_{nr}) \cong \langle -\omega \rangle \times \langle u_L \rangle$. Identifying $U(RC_3)$ with its image under $\pi^\times$, we obtain the chain of subgroups
$$
\pi^\times(U(RC_3)) \le U(RC_{3_{nr}}) \le U(\mathcal{M}_{nr})
$$
with $[U(\mathcal{M}_{nr}) : \pi^\times(U(RC_3))] = 2$, which implies that either $U(RC_{3_{nr}}) = \pi^\times(U(RC_3))$ or $U(RC_{3_{nr}}) = U(\mathcal{M}_{nr})$. It must be the latter: the unit in $U(RC_{3_{nr}})$ corresponding to $z = A_L + B_L\omega \in U(\mathcal{O}_L)$ cannot be pulled back via $\pi^\times$ to $U(RC_3)$, since $A_L + B_L \not\equiv \pm 1 \mod{3R}$. Hence $U(RC_{3_{nr}}) \cong U(\mathcal{M}_{nr}) \cong \langle -\omega \rangle \times \langle u_L \rangle$.
    \item \textbf{Case III: $(d,3)=3$.} Here $U(\mathcal{M}_{nr}) \cong \langle -\omega \rangle \times \langle \epsilon \rangle$ and $U(RC_3) \cong \langle -\omega \rangle \times \langle \epsilon^k \rangle$, where $k \in \{1, 2, 4\}$ is minimal such that $\epsilon^k \in R[\omega]$. When $k = 1$, $U(RC_{3_{nr}})$ is squeezed so $U(RC_{3_{nr}}) \cong U(RC_3)$. When $k \in \{2, 4\}$, any intermediate subgroup corresponds to $\epsilon^j$ for a divisor $j \mid k$; since $\epsilon^j \notin R[\omega]$ for $1 \le j < k$ due to denominators of $3$, we again obtain $U(RC_{3_{nr}}) \cong U(RC_3)$.
\end{itemize}

\subsection{Swan Subgroup}

We can now calculate the Swan subgroups using the knowledge of units in the norm-reduced group ring. Note that the results are already mentioned in \cite{replogle2004kernel}. This is done to demonstrate a different technique. 

From \cite{greither1999swan} we know we can calculate $T(RC_3)=\dfrac{U(\bar{R})}{\bar{\epsilon}(U(RC_{3_{nr}}))}$.

For $U(\bar{R})$ we can have 3 cases $C_8, C_2 \times C_2, C_6$ depending if $3$ is inert, split or ramify in $R$, respectively. 

\begin{itemize}
    \item $3$ ramifies. Under $\bar{\epsilon}$ the trivial units will get mapped to $\pm1$. As $U(RC_{3_{nr}})\cong U(RC_3)$, $v$ also must get mapped to $\pm 1$ (as $A+B=\pm 1 \mod 3R$. Therefore, $\bar{\epsilon}(U(RC_{3_{nr}}))\cong C_2$. Overall, $T(RC_3)\cong C_3$. 
    \item $3$ splits. \begin{itemize}
        \item $U(RC_{3_{nr}})\cong U(RC_3)$. In that case $\bar{\epsilon}(U(RC_{3_{nr}}))=\bar{\epsilon}(U(RC_3))$, so as withing the ramifies case  $\bar{\epsilon}(U(RC_{3_{nr}}))\cong C_2$. Overall, $T(RC_3)\cong \dfrac{C_2 \times C_2}{C_2}\cong C_2$. 
        \item $U(RC_{3_{nr}})\cong U(M_{nr})$. In that case, $\bar{\epsilon}(U(RC_{3_{nr}}))$, the non trivial units don't get mapped to $\pm 1$, as we showed, $A_L+B_L \not\equiv \pm 1 \mod 3R$. As it contain more than two elements, it must be the full $U(\bar{R})$. Overall,  $T(RC_3)\cong \dfrac{C_2 \times C_2}{C_2\times C_2}\cong \{1\}$.
    \end{itemize}
    \item $3$ inert. \begin{itemize}
        \item  $U(RC_{3_{nr}})\cong U(RC_3)$. Then, $T(RC_3)\cong \dfrac{C_8}{C_2}\cong C_4$
        \item  $U(RC_{3_{nr}})\cong U(M_{nr})$. In this case, $\bar{\epsilon}(U(RC_{3_{nr}}))$ strictly contains $\{\pm 1\} \cong C_2$ inside $U(\bar{R}) \cong C_8$. By Lagrange's Theorem, $\bar{\epsilon}(U(RC_{3_{nr}}))$ is isomorphic to either $C_4$ or $C_8$. It cannot be $C_8$: the torsion units $\langle -\omega \rangle$ map to $\{\pm 1\}$, while the single free generator $z$ satisfies
        $$(\bar{\epsilon}(z))^2 = \bar{\epsilon}(z^2) = \bar{\epsilon}(\pm\epsilon) \equiv \pm 1 \mod{3R},$$
and hence $(\bar{\epsilon}(z))^4 \equiv 1 \mod{3R}$. Thus every element in $\bar{\epsilon}(U(RC_{3_{nr}}))$ has order dividing $4$, forcing $\bar{\epsilon}(U(RC_{3_{nr}})) \cong C_4$. Therefore,
$$T(RC_3) \cong \frac{C_8}{C_4} \cong C_2.$$
    \end{itemize}
\end{itemize}

\section{The Gaussian Integers Case: $R = \mathbb{Z}[i]$}
Although we have focused so far on $d > 1$, we can apply the same methods to the case $d = 1$, where $K = \mathbb{Q}(i)$ and $R = \mathbb{Z}[i]$. The main difference is that $U(R) = \{\pm 1, \pm i\}$, so $TU(RC_3) \cong C_{12}$. Since $(1,3) = 1$, the real quadratic subfield is $F = \mathbb{Q}(\sqrt{3})$ with fundamental unit $\epsilon = 2 + \sqrt{3}$. Because $\alpha = 2 \equiv -1 \mod{3\mathbb{Z}[i]}$, we obtain $U(RC_3) = TU(RC_3) \times \langle v \rangle$, where $v=a+bg+cg^2$ satisfies,

\begin{equation*}
\begin{cases}
a+b+c=-1,\\ 
a-c=\alpha +\beta i=2+i,\\ 
b-c=2\beta i=2i.
\end{cases}
\end{equation*}

Solving this system yields $ v = 1 + (-1+i)g + (-1-i)g^2.$

Here $L = \mathbb{Q}(\zeta_{12})$ has Hasse index $m = 2$ and $U(\mathcal{O}_L) \cong \langle i\omega \rangle \times \langle u \rangle \cong C_{12} \times \mathbb{Z}$, where $u = i + (-1+i)\omega \in \mathbb{Z}[i][\omega]$ satisfies $u^2 = i\epsilon$. Since $TU(RC_3)$ maps onto $\langle i\omega \rangle \cong C_{12}$ and $u \in \mathbb{Z}[i][\omega]$, we obtain $U(RC_{3_{nr}}) \cong U(\mathcal{M}_{nr}) \cong U(\mathcal{O}_L)$.

For the Swan subgroup $T(RC_3)$, since $3$ is inert in $\mathbb{Z}[i]$, we have $U(\bar{R}) \cong C_8$. Under $\bar{\epsilon} : U(RC_{3_{nr}}) \to U(\bar{R})$, the trivial units map to $\{\pm 1, \pm i\} \cong C_4$, while $\bar{\epsilon}(u) = -1 - i \mod{3\mathbb{Z}[i]}$ has order $8$. Thus $\bar{\epsilon}(U(RC_{3_{nr}})) = U(\bar{R})$, so $T(RC_3) \cong \{1\}$.

\printbibliography[heading=subbibliography]
\end{document}